\documentclass[11pt]{article}
\usepackage[T1]{fontenc}
\usepackage{lmodern}
\usepackage{amsmath,amssymb,amsthm,mathtools}
\usepackage{microtype}
\usepackage[margin=1.16in]{geometry}
\usepackage{enumitem}
\usepackage[colorlinks=true,linkcolor=black,citecolor=black,urlcolor=black]{hyperref}
\usepackage[nameinlink,capitalise]{cleveref}
\usepackage{xcolor}
\usepackage{tikz}
\usepackage{placeins}
\usepackage{needspace}
\usetikzlibrary{arrows.meta,decorations.markings}
\usepackage{lineno}
\newtheorem{theorem}{Theorem}[section]
\newtheorem{proposition}[theorem]{Proposition}
\newtheorem{lemma}[theorem]{Lemma}
\newtheorem{corollary}[theorem]{Corollary}
\theoremstyle{definition}

\theoremstyle{remark}

\newcommand{\cH}{\mathcal H}
\newcommand{\dist}{\operatorname{dist}}
\newcommand{\Area}{\operatorname{area}}
\newcommand{\rank}{\operatorname{rank}}
\newcommand{\im}{\operatorname{im}}

\newcommand{\Z}{\mathbb Z}

\title{Short homology bases of translation surfaces with one or two cone points}
\author{Peter Buser, Achintya Dey, Eran Makover and Bjoern Muetzel}
\date{\today}

\begin{document}
\maketitle

\begin{abstract}
Let $S$ be a closed translation surface of genus $g \ge 2$ with either a single cone point or two cone points and $\Area(S)=4\pi g$. In this paper we consider the metric dual graph $G_D$ of the Voronoi graph $G_V$ whose seeds are the cone point(s). In the generic case $G_D$ is a Delaunay triangulation. Using area arguments combined with the Gauss-Bonnet theorem we show that for any $\lambda \in (0, 1)$ there exist $\lfloor \lambda \cdot g\rfloor$ homologically independent loops of length at most $C(\lambda)$, where $C(\lambda)$ is a constant that depends only on $\lambda$. This collection of loops can be extended to a homology basis. We also give refined estimates that take into account the length of the shortest saddle connection.
\end{abstract}

\section{Introduction}

A translation surface $S$ is a closed flat surface with finitely many cone singularities and transition maps given by translations (see, for example, \cite{ma,wr,zo} for an overview). Equivalently, a translation surface can be described as a pair $S = (X,\omega)$, where $X$ is a Riemann surface and $\omega$ is a non-zero holomorphic $1$-form, whose zeros correspond to the cone singularities of the associated flat metric. A saddle connection is a geodesic segment joining cone points, possibly the same cone point, with no cone point in its interior. In the local coordinates induced by $\omega$, one has $\omega=dz$, and for a saddle connection $\gamma$, its length is $\ell(\gamma)=\int_\gamma \left| \omega \right|$.

A standard problem in systolic geometry is to control the lengths of homologically independent loops in terms of the topology and area of the surface. For a general translation surface of genus $g\ge2$, the authors combined the Voronoi graph with its metric dual and obtained the following result in \cite{bdmm}. For a surface of $\Area(S)=4\pi g$, there is a family of $\lfloor\lambda g\rfloor$ homologically independent loops of length $O(\log g)$ for every fixed $0<\lambda<1$. The purpose of this companion paper is to show that the geometry of surfaces with only one or two cone points allows us to pass from an $O(\log g)$ bound to an $O(1)$ bound. A result of this order for $\lfloor 2g \lambda /3\rfloor$ homologically independent loops has been obtained in \cite{bmm} for hyperelliptic surfaces in any stratum. \\

We first treat the case of a surface $S$ in the minimal stratum. For a surface $S\in\cH(2g-2)$ the Voronoi graph $G_V$ whose seed is the cone point $p_1$ has a single face, while the metric dual graph $G_D$ has one vertex. Hence every edge of $G_D$ is a saddle connection from $p_1$ to itself, forming a loop. In the generic case there are $6g-3$ such loops (see \cite{bdmm}, Prop. 2.5). The question is how many short loops we can extract whose homology classes can be extended to a homology basis. In this paper we give a partial answer to this question. To this end we consider the subgraph $G_{DR}$ of $G_D$ that contains all edges of $G_D$ of length smaller than $2R$. We then cut the surface along these edges. Using area arguments and the Gauss-Bonnet theorem we can relate the angles around $p_1$ between the edges of $G_{DR}$ to the Euler characteristics of the obtained subsurfaces in the decomposition. This allows us to estimate the homology rank of $G_{DR}$. The main result is the following.

\begin{theorem}[Half-rank bound in $\cH(2g-2)$]\label{thm:main_intro}
Let $S\in\cH(2g-2)$ be a translation surface of genus $g\ge2$ with $\Area(S)=4\pi g$. Let $\delta$ be a shortest saddle connection of length $\ell_1=\ell(\delta)$. Then there exist homologically independent saddle loops $(\alpha_i)_{i=1,\ldots,g}$ in $S$ that can be extended to a basis of $H_1(S,\Z)$, such that
\begin{equation}\label{eq:main-refined}
 \ell(\alpha_i)\le
 \sqrt{\frac{16g-(g+i-2)\ell_1^2}{g-i+1}}
 \le4\sqrt{\frac{g}{g-i+1}},
 \quad  \text{ \ for all \ } i \in \{1,2,\ldots, g\}.
\end{equation}
Moreover, $\sum_{i=1}^g\ell(\alpha_i)<8g$.
\end{theorem}

Expressing this result in terms of a portion of the homology, we obtain:

\begin{corollary}\label{cor:fixed-proportion_intro}
Let $S\in\cH(2g-2)$ be a translation surface of genus $g\ge2$ with $\Area(S)=4\pi g$. Then for any $\lambda\in(0,1)$ there are $\lfloor\lambda g\rfloor$ homologically independent saddle loops $(\alpha_i)_i$ that can be extended to a homology basis of $H_1(S,\Z)$ and satisfy
\[
 \ell(\alpha_i)\le \frac{4}{\sqrt{1-\lambda}},
 \quad  \text{ \ for all \ } i \in \{1,2,\ldots,\lfloor\lambda g\rfloor \}.
\]
\end{corollary}

The second case is a surface in a stratum  with two cone points 
\[
 \cH(k_1,k_2),\text{ \ \ where \ \ } k_1+k_2=2g-2.
\]
The dual graph $G_D$ now has two vertices. Thus a dual edge joining the cone points is not itself a cycle, and this is the source of the factor two in the final estimate in this case:

\begin{theorem}[Half-rank bound in $\cH(k_1,k_2)$]\label{thm:two-main-intro}
Let $S\in\cH(k_1,k_2)$ be a translation surface of genus $g\ge2$ with $\Area(S)=4\pi g$. Let $\ell_1$ be the length of a shortest saddle connection. Then there exist homologically independent loops $(\alpha_i)_{i=1,\ldots,g}$ in $S$ that can be extended to a basis of $H_1(S,\Z)$, such that
\begin{equation}\label{eq:two-main-intro}
 \ell(\alpha_i)\le
 2\sqrt{\frac{16g-(g+i-1)\ell_1^2}{g-i+1}}
 \le8\sqrt{\frac{g}{g-i+1}},
 \quad  \text{ \ for all \ } i \in \{1,2,\ldots, g\}.
\end{equation}
Moreover, $\sum_{i=1}^g\ell(\alpha_i)<16g$.
\end{theorem}

In particular, for every fixed $0<\lambda<1$, every surface in this stratum contains $\lfloor\lambda g\rfloor$ homologically independent graph cycles of $G_D$ which can be extended to an integral homology basis and satisfy
\[
 \ell(\alpha_i)\le \frac{8}{\sqrt{1-\lambda}}.
\]
Thus in both cases there are always almost $g$ homologically independent loops in $S$ that can be extended to a basis of $H_1(S,\Z)$ whose length is shorter than a constant. The main topological input is \cite{bdmm}, Proposition 3.1 which describes the homology images of complementary subsurfaces and provides the rank computation:

\begin{proposition}\label{prop:subsurface}
Let $S$ be a closed oriented surface of genus $g\geq1$, let $N\subset S$ be a compact subsurface, possibly disconnected, and set $M=\overline{S\setminus\operatorname{int}(N)}$. Define
\[
U=\im\bigl(H_1(N,\Z)\to H_1(S,\Z)\bigr),
\qquad
W=\im\bigl(H_1(M,\Z)\to H_1(S,\Z)\bigr).
\]
Then $U$ and $W$ are primitive subgroups of $H_1(S,\Z)$ and $\rank U+\rank W=2g$.
\end{proposition}

We recall that a subgroup $\widetilde U\subseteq H_1(S,\Z)$ is \textit{primitive} if $H_1(S,\Z)/\widetilde U$ is torsion-free, equivalently, any $\Z$-basis of $\widetilde U$ can be extended to one of $H_1(S,\Z)$.

The paper is organized as follows. In \cref{sec:geometry} we describe the geometry of the Voronoi graph and its dual in the strata with one or two cone points. In \cref{sec:sectors} we cut the surface along the graph $G_{DR}$, and we apply the Gauss-Bonnet theorem to the complementary components.  The conversion to the homology rank is carried out in \cref{sec:rank}, using Proposition~\ref{prop:subsurface}.  Finally, \cref{sec:successive} proves Theorem~\ref{thm:main} and uses the same proposition to obtain the basis elements of the integral homology and the half-rank theorems.

\section{The Voronoi graph and its dual}\label{sec:geometry}

In this section we gather some facts about the Voronoi graph and its dual in the strata with one or two cone points. We start with some general observations for translation surfaces and then focus on the two special cases. For Voronoi and Delaunay decompositions of translation surfaces see \cite{am}, Section 3.6\\

Let $S$ be a translation surface of genus $g \geq 2$ with cone points $p_1,\ldots,p_n$, such that the angle at $p_i$ is 
\[
\Theta_i = 2\pi(k_i +1). 
\]

We scale the surface such that the area $\Area(S)$ is $4\pi g$. We recall that a saddle connection is a geodesic segment from one cone point to another, possibly the same, without any other cone point in its interior. Let $\delta$ be a (globally) shortest saddle connection, and set $\ell_1:=\ell(\delta)$. Let $G_V$ be the Voronoi graph whose seeds are the cone points and let $G_D$ be its metric dual graph with vertices $(p_i)_i$ and edges that are saddle connections, defined as follows. Let $e$ be an edge of $G_V$ separating the Voronoi regions of $p_i$ and $p_j$, where possibly $i=j$, and let $x$ be a point in the interior of $e$. Let $D_x$ be an isometrically immersed (not necessarily embedded) Euclidean disk of radius $\dist(x,\{p_1,\ldots,p_n\})$ centered at $x$, whose interior contains no cone point. The two shortest segments from $x$ to the cone points end in lifts of $p_i$ and $p_j$ on the boundary of $D_x$, and the dual edge $e^*$ is the image of the chord of $D_x$ joining these two points. Every other point of $e$ yields the same saddle connection $e^*$. As all points of $e$ are equidistant from the endpoints of $e^*$, the line containing $e$ is the perpendicular bisector of $e^*$. We emphasize that $e^*$ need not intersect $e$: this happens if a triangle of $G_D$ with side $e^*$ has an obtuse angle opposite to $e^*$, see \cite{bdmm}. The graph $G_D$ is the $1$-skeleton of the Delaunay decomposition of $S$ in \cite{am}, Section 3.6, with one edge for each Voronoi edge. In the generic case, the faces of $G_D$ are triangles and $G_D$ is a Delaunay graph. We first prove the following fact about shortest saddle connections: 

\begin{lemma}[Shortest saddle connections are in $G_D$]\label{lem:shortest-dual}
Let $S$ be any translation surface of genus $g \geq 2$, and let the cone points be the seeds of its Voronoi graph $G_V$. Let $\delta$ be a (globally) shortest saddle connection of $S$. Then $\delta$ is an edge of $G_D$.
\end{lemma}

\begin{proof}
Let $\delta$ be a shortest saddle connection connecting the cone points $q_0$ and $q_1$, where possibly $q_0 = q_1$. Lift $S$ to its universal cover and let the lift $\tilde\delta$ of $\delta$ join the distinct lifts $\tilde{q}_0$ of $q_0$ and $\tilde{q}_1$ of $q_1$. The universal cover of $S$ is a CAT(0) space, because every cone angle is at least $4\pi$. Therefore the segment $\tilde\delta$ is globally minimizing. Let $\tilde{m}$ be the midpoint of $\tilde\delta$ and $m$ be the corresponding point on $\delta$. Then
\[
 \dist(\tilde{m},\tilde{q}_0)=\dist(\tilde{m},\tilde{q}_1)=\frac{\ell_1}{2}.
\]
No lift $\tilde{q}$ of a cone point $q$ can be closer to $\tilde{m}$, since joining it to $\tilde{q}_0$ or $\tilde{q}_1$ would again yield a geodesic of length less than $\ell_1$ between two singular lifts, which is a concatenation of saddle connections, each shorter than $\ell_1$. Nor can a third lift of a cone point be at the same distance: the directions from $\tilde{m}$ to $\tilde{q}_0$ and $\tilde{q}_1$ are opposite, so the direction to a third lift makes angle strictly smaller than $\pi$ with one of them. The resulting broken geodesic has a corner of angle less than $\pi$ at $\tilde{m}$ and can therefore be shortened, producing a path of length less than $\ell_1$ between two lifts of the cone points. This gives the same contradiction.

Thus $\tilde{q}_0$ and $\tilde{q}_1$ are exactly the two closest singular lifts to $\tilde{m}$. So the point $m$ lies in the interior of the Voronoi side, which is either separating two cells or the boundary of one cell, and $\delta$ is the dual edge of this side. Indeed, taking $x=m$ in the definition of the dual edge, the disk $D_m$ has radius $\ell_1/2$ and $\delta$ is its diameter joining the two closest singular points.
\end{proof}

We also recall the following standard observation for saddle connections that are loops.

\begin{lemma}\label{lem:closed-saddle-nonseparating}
Every closed saddle connection on a translation surface $S$ is non-separating.
\end{lemma}

\begin{proof}
Let $\gamma$ be a closed saddle connection on the translation surface $S =(X,\omega)$. Suppose, for contradiction, that $\gamma$ is separating. Then $X\setminus\gamma$ has two connected components, say $X_1$ and $X_2$, and, after choosing the appropriate orientation, $
\partial X_1=\gamma.$ Since $\omega$ is a holomorphic $1$-form, locally we can write $
\omega=f(z)\,dz,
$ where $f$ is holomorphic. Hence $f_{\bar z}=0$ by the Cauchy--Riemann equations, and therefore
\[
df=f_z\,dz+f_{\bar z}\,d\bar z=f_z\,dz=f'(z)\,dz
\quad\Longrightarrow\quad
d\omega=d(f(z)\,dz)=df\wedge dz=f'(z)\,dz\wedge dz=0.
\]

Thus $\omega$ is a closed $1$-form. By Stokes' theorem,

$$
\int_\gamma\omega
=
\int_{\partial X_1}\omega
=
\int_{X_1}d\omega
=
0.
$$

On the other hand, since $\gamma$ is a saddle connection, it is a straight geodesic segment in translation coordinates, where $\omega=dz$. Thus
$
\int_\gamma\omega
$ is the holonomy vector of $\gamma$, and consequently
$
\left|\int_\gamma\omega\right|= \int_\gamma \left|\omega\right|=\ell(\gamma)>0.
$ This contradicts $\int_\gamma\omega=0$. Therefore $\gamma$ is non-separating.
\end{proof}

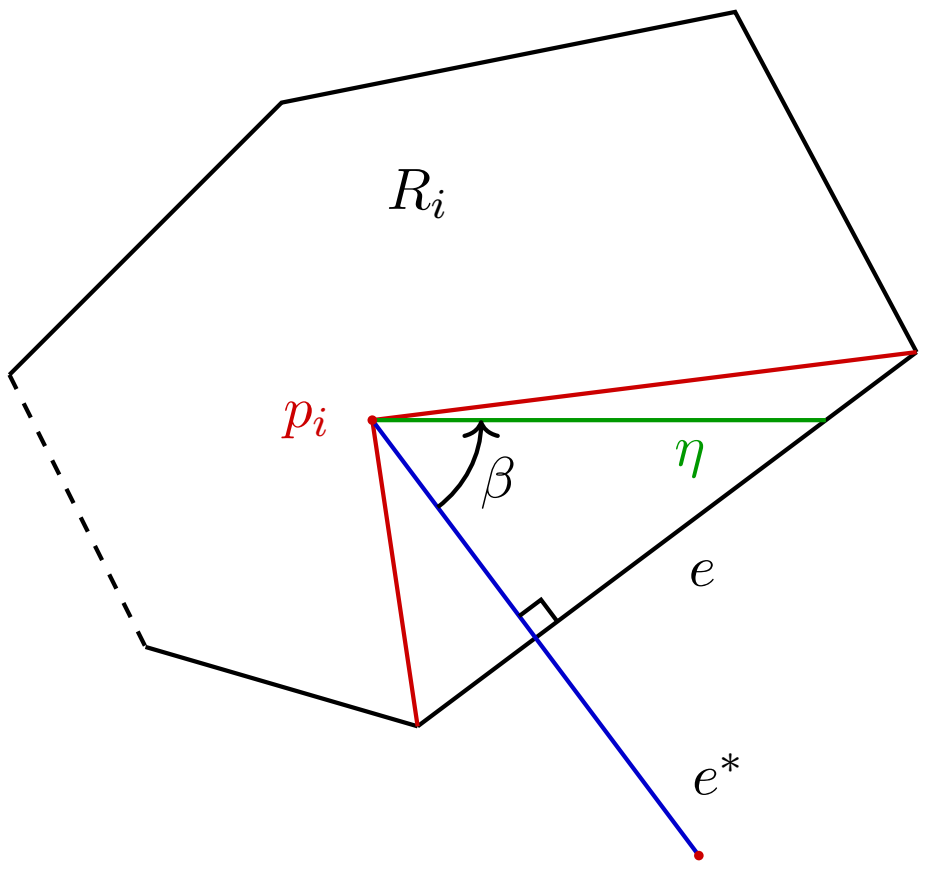
\begin{figure}[htbp]
    \centering
    \begin{tikzpicture}[scale=0.6]
        % --- Define Coordinates ---
        \coordinate (P) at (0,0);
        
        % Polygon Vertices
        \coordinate (V1) at (6, 0.75);      % Rightmost vertex
        \coordinate (V2) at (0.5, -3.375); % Bottom vertex
        \coordinate (V3) at (-2.5, -2.5);  % Bottom-left vertex
        \coordinate (V4) at (-4, 0.5);     % Top of dashed edge
        \coordinate (V5) at (-1, 3.5);     % Top-left vertex
        \coordinate (V6) at (4, 4.5);      % Top-right vertex

        % --- Draw the Polygon Boundary ---
        \draw[thick] (V1) -- (V6) -- (V5) -- (V4);
        \draw[thick, dashed] (V4) -- (V3);
        \draw[thick] (V3) -- (V2);
        
        % --- Draw the edge e (intersected by blue ray) ---
        \draw[thick] (V2) -- (V1) node[midway, below right] { $e$};

        % --- Draw the Red Triangle ---
        \draw[thick, red!80!black] (P) -- (V1);
        \draw[thick, red!80!black] (P) -- (V2);

        % --- Draw the Green Segment (d) ---
        % It goes from P horizontally to the edge (V1-V2).
        \coordinate (D_end) at (5, 0); 
        \draw[thick, green!60!black] (P) -- (D_end);
        \node[green!60!black, below] at (3.5, 0) { $\eta$};

        % --- Draw the Blue Ray (delta = e*) ---
        % Intersects the edge perpendicularly.
        \coordinate (Intersection) at (1.8, -2.4);
        
        % To make the intersection point the exact midpoint of delta, 
        % DeltaEnd is placed at 2 * Intersection = (3.6, -4.8)
        \coordinate (DeltaEnd) at (3.6, -4.8); 
        
        \draw[thick, blue!80!black] (P) -- (DeltaEnd);
        \fill[red!80!black] (DeltaEnd) circle (1.5pt); % Red dot at the end
        
        % Label adjusted to sit centered on the outer half of the blue segment
        \node[black, right] at (3.3, -3.9) { $e^*$};

        % --- Right Angle Mark ---
        % Drawn manually using orthogonal vectors from the intersection
        \draw[thick] (1.62, -2.16) -- (1.86, -1.98) -- (2.04, -2.22);

        % --- Angle Beta (Counterclockwise with arrow) ---
        \draw[thick, ->] (-53.13:1.2) arc (-53.13:0:1.2);
        \node at (-26.5:1.55) { $\beta$};

        % --- Point p and Region R_i Labels ---
        \fill[red!80!black] (P) circle (1.5pt);
        \node[red!80!black, left, xshift=-4pt] at (P) { $p_i$};
        \node[black] at (0.5, 2.5) { $R_i$};

    \end{tikzpicture}
    \caption{Voronoi region $R_i$ around the cone point $p_i$ with Voronoi edge $e$ and dual edge $e^*$, and a ray $\eta$ meeting the edge $e \subset \partial R_i$.}
    \label{fig:voronoi-region}
\end{figure}

A graph $G$ is \textit{cellular} if the faces of $G$ are topological disks. If $G$ is a cellular graph, then so is its dual graph $G^*$. Both the Voronoi graph and its dual are cellular embedded graphs. Therefore the full dual graph $G_D$ carries all of the first homology, meaning the inclusion $G_D\hookrightarrow S$ induces a homomorphism
\begin{equation}\label{eq:dual-surjection}
   H_1(G_D,\Z)\longrightarrow H_1(S,\Z) \text{ \ \  that is surjective}.
\end{equation}
Let $R_i$ be a Voronoi cell around $p_i$ obtained by cutting $S$ along $G_V$ (see Figure \ref{fig:voronoi-region}). $R_i$ is a star-shaped polygonal region with center $p_i$ of angle $\Theta_i$, with the boundary edges occurring in cyclic order counterclockwise. If $e$ is a side of $G_V$, then $e^*$ is the dual edge in $G_D$ of length $\ell(e^*)$. The line containing $e$ is the perpendicular bisector of $e^*$ and hence lies at distance $\frac{\ell(e^*)}{2}$ from $p_i$. Let $\eta$ be a radial ray with endpoint on $e$ and forming the angle $\beta$ at $p_i$ with $e^*$, then
\begin{equation}\label{eq:cosine}
  \ell(\eta) \ge \frac{\ell(e^*)}{2}
  \qquad\text{and}\qquad |\beta|<\frac{\pi}{2}.
\end{equation}
This holds whether or not $e^*$ intersects $e$.

 Furthermore, for later use, let $M$ be a translation surface with $n$ cone points $(p_i)_i$ in its interior and a possibly empty piecewise-geodesic boundary $\partial M$, consisting of geodesic segments at $m$ boundary vertices. Then the Gauss-Bonnet theorem applied to $M$ gives

\begin{equation}
        -2\pi \sum_{i=1}^{n}  k_i  + \sum_{j=1}^m (\pi -  \beta_j) = 2\pi \chi(M),
\label{eq:Gauss-Bonnet}         
\end{equation}
where $2\pi (k_i+1)$ is the angle at the cone point $p_i$ and $\pi-\beta_j$ is the exterior turning angle at the $j$th boundary vertex.

\begin{lemma}[Inner cone disks]\label{lem:inner-disks}
Let $S$ be a translation surface of genus $g \geq 2$ with $n$ cone points $(p_i)_i$ and area $\Area(S) = 4\pi g$. Let $\ell_1$ be the length of a shortest saddle connection. Then the open cone disks $D_{\ell_1/2}(p_i)$ are embedded and pairwise disjoint. Hence
\begin{equation}\label{eq:ell1-bound-general}
 \frac\pi4(2g+n-2)\ell_1^2\le\Area(S),
 \quad \text{ \ or \ } \quad
 \ell_1^2\le\frac{16g}{2g+n-2}.
\end{equation}
In particular,
\begin{equation}\label{eq:ell1-bounds}
 \ell_1^2\le\frac{16g}{2g-1} \quad \text{ \ \ for \ \ } n = 1 ,
 \qquad
 \ell_1^2\le8\quad \text{ \ \ for \ \ } n=2 .
\end{equation}
\end{lemma}

This inner-disk estimate is a special case of \cite{chmw}, Theorem 1.7.

\begin{proof}
Every Voronoi side incident to $p_i$ is at distance at least one half the length of its dual saddle connection and therefore at distance at least $\ell_1/2$. Thus the stated disks lie in the interiors of the Voronoi regions. Their total area is
\[
 \sum_{i=1}^n\frac{\Theta_i}{2}\left(\frac{\ell_1}{2}\right)^2
 =\frac\pi4\left(\sum_{i=1}^n(k_i+1)\right)\ell_1^2
 =\frac\pi4(2g+n-2)\ell_1^2 \le \Area(S).
\]
The result then follows from the fact that $\sum_{i=1}^n k_i = 2g-2$ and $\Area(S)=4\pi g$.
\end{proof}

\section{The short edge subgraph and the Gauss-Bonnet theorem}\label{sec:sectors}

From now on, let $S$ be a translation surface with either one cone point $p_1$ or two cone points, $p_1$ and $p_2$. For $R>0$, let $G_{DR}$ be the union of all edges of $G_D$ of length strictly less than $2R$. We will call this graph the \textit{short edge subgraph}
\begin{equation}\label{eq:GR}
 G_{DR}:=\bigcup_{\ell(e^*)<2R}e^*\subset G_D,
 \quad \text{ \ and set \ } \quad
 r_R:=\rank\im\bigl(H_1(G_{DR},\Z)\to H_1(S,\Z)\bigr).
\end{equation}

We call a cone point that is a vertex of $G_{DR}$ an \textit{active} cone point. Assume for now that $G_{DR}$ is nonempty. Then $2R>\ell_1$. Define
\begin{equation}\label{eq:Delta}
 \Delta_R:=R^2-\frac{\ell_1^2}{4}>0.
\end{equation}

In particular, if a shortest saddle connection joins $p_1$ to $p_2$, then for every $R>\ell_1/2$ this edge belongs to $G_{DR}$, so both cone points are active.

If only one cone point is active, then $G_{DR}$ is a bouquet of saddle loops. If two are active, $G_{DR}$ has saddle loops, saddle connections between the two cone points, or both. Let $D_\epsilon(p_i)$ be a small disk around an active cone point $p_i$. Then the edges of $G_{DR}$ in the disk are radial straight line segments starting in $p_i$. We may assume that these segments are put in cyclic order, counterclockwise around the cone point $p_i$. Let $(d_{i,j})_{j=1,\ldots,s_i}$ be the segments and let $(\beta_{i,j})_{j=1,\ldots,s_i}$ be the angular sizes of the gaps between consecutive segments, where $\beta_{i,j}$ is the angle on the left-hand side of the oriented segment $d_{i,j}$, starting in $p_i$. Then
\[
   \sum_{j=1}^{s_i}\beta_{i,j}=2\pi(k_i +1).
\]
For a gap of angle $\beta$, the set of directions that are at angular distance at least $\pi/2$ from both boundary segments has width
\[
   (\beta-\pi)_+:=\max\{\beta-\pi,0\}.
\]
A ray $\eta$ starting at $p_i$ in this central set cannot meet the Voronoi boundary in an edge $e$ before radius $R$: otherwise the dual edge $e^*$ of $G_D$ would have length less than $2R$ and hence belong to $G_{DR}$, while \eqref{eq:cosine} would force the ray to make angle strictly less than $\pi/2$ with one of the segments at $p_i$. Thus, the central part of an active gap contains no other edges of $G_{DR}$. We can now strengthen the sector estimate as follows.

\begin{lemma}[Active sectors and inactive disks]\label{lem:active-inactive}
For $R>\ell_1/2$ the following statements hold.
\begin{enumerate}[label=(\roman*)]
\item At an active cone point, the central directions of width $(\beta-\pi)_+$ in any angular gap of size $\beta$ remain in the Voronoi region from radius $\ell_1/2$ to radius $R$.
\item At an inactive cone point $p_i$, the full cone disk $D_R(p_i)$ lies in its Voronoi region.
\end{enumerate}
\end{lemma}

The inner disks and the sectors supplied by this lemma are disjoint. Therefore
\begin{equation}\label{eq:unified-sector}
 \Area(S)\ge
 \frac\pi4(2g+n-2)\ell_1^2
 +\pi\Delta_R\sum_{p_i\ \notin G_{DR}} (k_i +1)
 +\frac{\Delta_R}{2}
   \sum_{p_i\ \in G_{DR}}\sum_{j=1}^{s_i}(\beta_{i,j}-\pi)_+.
\end{equation}

\begin{figure}[!t]
\centering
\begin{tikzpicture}[
    scale=0.8,
    midarrow/.style={postaction={decorate,decoration={
        markings,
        mark=at position 0.55 with {\arrow{Stealth[length=2mm]}}
    }}},
    redarrow/.style={postaction={decorate,decoration={
        markings,
        mark=at position 0.55 with {\arrow{Stealth[length=2mm, red]}}
    }}},
    bluearrow/.style={postaction={decorate,decoration={
        markings,
        mark=at position 0.55 with {\arrow{Stealth[length=2mm, cyan]}}
    }}},
    vertex/.style={circle, fill=red, inner sep=1.2pt}
]

% ==========================================
% TOP LEFT: Polygonal Presentation
% ==========================================
\begin{scope}[shift={(1,0)}, scale=1.2]
    % Vertices (e_1* and e_2* have length 1.2, e_5* has length 2.0, so e_1*, e_2* < e_5*)
    \node[vertex] (v00) at (0,0) {};
    \node[vertex] (v10) at (2,0) {};
    \node[vertex] (v20) at (4,0) {};
    
    \node[vertex] (v01) at (0,1.2) {};
    \node[vertex] (v11) at (2,1.2) {};
    \node[vertex] (v21) at (4,1.2) {};
    
    \node[vertex] (v02) at (0,3.2) {};
    \node[vertex] (v12) at (2,3.2) {};

    % Bottom Edge
    \draw[midarrow] (v00) -- (v10) node[midway, below] {$e^*_4$};
    \draw[midarrow] (v10) -- (v20) node[midway, below] {$e^*_6$};

    % Middle Horizontal Edge
    \draw[midarrow] (v01) -- (v11) node[midway, above] {$e^*_3$};
    \draw[midarrow] (v11) -- (v21) node[midway, above] {$e^*_6$};

    % Top Horizontal Edge
    \draw[midarrow] (v02) -- (v12) node[midway, above] {$e^*_4$};

    % Left Vertical Edges
    \draw[cyan, midarrow] (v00) -- (v01) node[midway, left] {$e^*_2$};
    \draw[midarrow] (v01) -- (v02) node[midway, left] {$e^*_5$};

    % Middle Vertical Edges
    \draw[red, midarrow] (v10) -- (v11) node[midway, right] {$e^*_1$};
    \draw[midarrow] (v11) -- (v12) node[midway, right] {$e^*_5$};

    % Right Vertical Edge
    \draw[cyan, midarrow] (v20) -- (v21) node[midway, right] {$e^*_2$};

    % ------------------------------------------
    % Interior Angle Arcs (Corners of the 3 blocks)
    % ------------------------------------------
    \def\arcrad{0.25}
    \tikzset{myarc/.style={-Stealth, thin}}
    
    % Bottom-left rectangle
    \draw[myarc] (v00) ++(\arcrad,0) arc (0:90:\arcrad);
    \draw[myarc] (v10) ++(0,\arcrad) arc (90:180:\arcrad);
    \draw[myarc] (v11) ++(-\arcrad,0) arc (180:270:\arcrad);
    \draw[myarc] (v01) ++(0,-\arcrad) arc (270:360:\arcrad);
    
    % Bottom-right rectangle
    \draw[myarc] (v10) ++(\arcrad,0) arc (0:90:\arcrad);
    \draw[myarc] (v20) ++(0,\arcrad) arc (90:180:\arcrad);
    \draw[myarc] (v21) ++(-\arcrad,0) arc (180:270:\arcrad);
    \draw[myarc] (v11) ++(0,-\arcrad) arc (270:360:\arcrad);
    
    % Top-left rectangle
    \draw[myarc] (v01) ++(\arcrad,0) arc (0:90:\arcrad);
    \draw[myarc] (v11) ++(0,\arcrad) arc (90:180:\arcrad);
    \draw[myarc] (v12) ++(-\arcrad,0) arc (180:270:\arcrad);
    \draw[myarc] (v02) ++(0,-\arcrad) arc (270:360:\arcrad);
\end{scope}

% ==========================================
% TOP RIGHT: Vertex Link (Circle)
% ==========================================
\begin{scope}[shift={(9.5, 2)}]
    \draw[thick] (0,0) circle (1.8cm);
    \node[vertex] (center) at (0,0) {};
    
    % Rays
    \draw[red, midarrow] (center) -- (120:1.8) node[near end, left] {$e^*_1$};
    \draw[red] (center) -- (60:1.8) node[near end, right] {$e^*_1$};
    
    \draw[cyan] (center) -- (290:1.8) node[near end, right] {$e^*_2$};
    \draw[cyan, midarrow] (center) -- (250:1.8) node[near end, left] {$e^*_2$};
    
    \node[red] at (90:1.3) {$\pi$};
    \node at (160:1.1) {$2\pi$};
    \node at (20:1.1) {$2\pi$};
    \node[cyan] at (270:1.3) {$\pi$};

    % ------------------------------------------
    % Sector Angle Arcs forming a single circle
    % ------------------------------------------
    \def\arcr{0.6}
    % Top \pi sector (red)
    \draw[-Stealth, thick, red] (60:\arcr) arc (60:120:\arcr);
    % Left 2\pi sector (black)
    \draw[-Stealth, thick] (120:\arcr) arc (120:250:\arcr);
    % Bottom \pi sector (cyan)
    \draw[-Stealth, thick, cyan] (250:\arcr) arc (250:290:\arcr);
    % Right 2\pi sector (black)
    \draw[-Stealth, thick] (290:\arcr) arc (290:420:\arcr);
\end{scope}

% ==========================================
% MIDDLE: Figure Eight (G_DR)
% ==========================================
\begin{scope}[shift={(6, -1.8)}]
    \node at (-4.5, 0) {The graph $G_{DR}$:};
    
    % Left Loop (Red)
    \draw[red, thick] 
    (0,0) to[out=135, in=90] (-1.5,0) to[out=-90, in=-135] (0,0);
    \node[red] at (-1.5, 0.7) {$e^*_1$};
    
    % Right Loop (Blue)
    \draw[cyan, thick] 
    (0,0) to[out=45, in=90] (1.5,0) to[out=-90, in=-45] (0,0);
    \node[cyan] at (1.5, 0.7) {$e^*_2$};

    \node[vertex] at (0,0) {};
\end{scope}

% Text between middle and bottom
\node at (6, -3.2) {Components after cutting the surface along $G_{DR}$};
\node at (3, -3.9) {$S_1$};
\node at (9, -3.9) {$S_2$};

% ==========================================
% BOTTOM LEFT: Surface S_1
% ==========================================
\begin{scope}[shift={(3, -4.9)}, scale=0.65]
    % Red ellipse (Top Left) - labeled e_1*
    \draw[red, thick] (-1.2, 0) ellipse (1.2 and 0.4);
    \node[red, above] at (-1.2, 0.4) {$e^*_1$};
    
    % Cyan ellipse (Top Right) - labeled e_2*
    \draw[cyan, thick] (1.2, 0) ellipse (1.2 and 0.4);
    \node[cyan, above] at (1.2, 0.4) {$e^*_2$};
    
    % Purple handle upper part
    \draw[thick, dashed] (0, 0) .. controls (-0.7, -0.5) and (-0.7, -1.5) .. (0, -2);
    \draw[thick] (0, 0) .. controls (0.7, -0.5) and (0.7, -1.5) .. (0, -2);
    
    % Black handle inner hole
    \draw[thick] (0, -2) .. controls (-0.5, -3) and (-0.5, -4.5) .. (0, -5.5);
    \draw[thick] (0, -2) .. controls (0.5, -3) and (0.5, -4.5) .. (0, -5.5);
    
    % Blue outline
    \draw[thick] (-2.4, 0) .. controls (-3.5, -3) and (-1.5, -6.5) .. (0, -6.5) .. controls (1.5, -6.5) and (3.5, -3) .. (2.4, 0);
    
    % Connection Vertex
    \node[circle, fill=red, inner sep=1.5pt] at (0, 0) {};
\end{scope}

% ==========================================
% BOTTOM RIGHT: Surface S_2 
% ==========================================
\begin{scope}[shift={(9, -4.9)}, scale=0.65]
    % Red ellipse (Top Left) - labeled e_1*
    \draw[red, thick] (-1.2, 0) ellipse (1.2 and 0.4);
    \node[red, above] at (-1.2, 0.4) {$e^*_1$};
    
    % Cyan ellipse (Top Right) - labeled e_2*
    \draw[cyan, thick] (1.2, 0) ellipse (1.2 and 0.4);
    \node[cyan, above] at (1.2, 0.4) {$e^*_2$};
    
    % black teardrop (flipped downwards: y -> -y)
    \draw[thick] (0, 0) .. controls (-0.8, -1) and (-0.3, -3.5) .. (0, -3.5) .. controls (0.3, -3.5) and (0.8, -1) .. (0, 0);
    
    % Black outline (flipped downwards: y -> -y)
    \draw[thick] (-2.4, 0) .. controls (-3.5, -3.5) and (-1.5, -6) .. (0, -6) .. controls (1.5, -6) and (3.5, -3.5) .. (2.4, 0);
    
    % Connection Vertex
    \node[circle, fill=red, inner sep=1.5pt] at (0, 0) {};
\end{scope}

% ==========================================
% BOTTOM TEXT
% ==========================================
\node at (3, -9.6) {$g(S_1)=1$, boundary = 1};
\node at (9, -9.6) {$g(S_2)=0$, boundary = 2};

\end{tikzpicture}
\caption{Top left: The L-shape translation surface in $\mathcal{H}(2)$ with its short edge subgraph $G_{DR}$ with edges $e^*_1$ and $e^*_2$. Top right: A disk around the cone point of angle $6\pi$. Bottom: Cutting the L-shape along $G_{DR}$ we obtain the complementary components $S_1$ and $S_2$.}
\label{fig:short-edge-cut}
\end{figure}
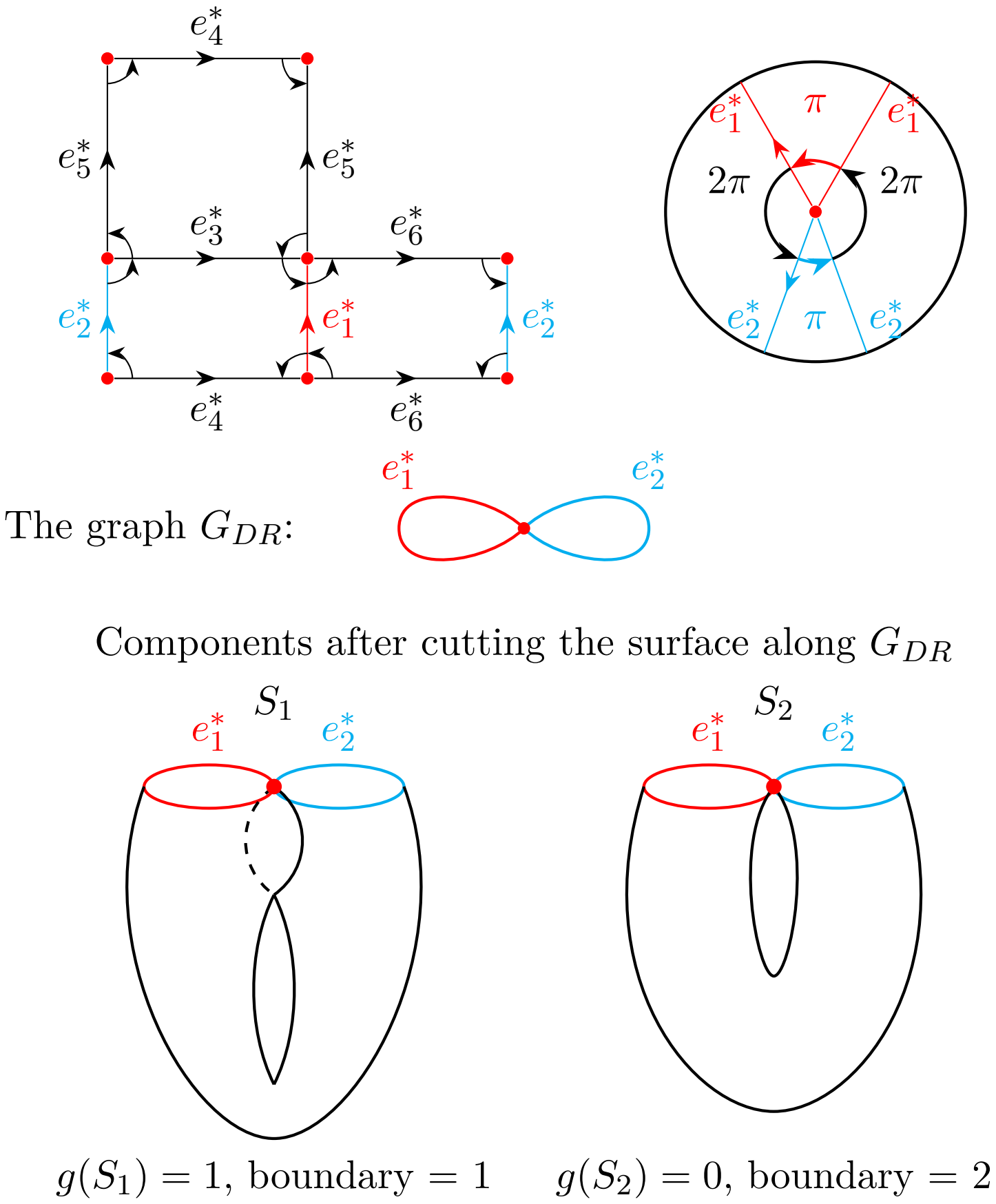
\begin{figure}[!t]
    \centering
    \begin{tikzpicture}[
        % Global Styles shared across all sub-figures
        midarrow/.style={postaction={decorate,decoration={
            markings, mark=at position 0.55 with {\arrow{Stealth[length=2.5mm]}}
        }}},
        vertex_black/.style={circle, fill=black, inner sep=1.5pt},
        vertex_red/.style={circle, fill=red, inner sep=1.5pt},
        arc_black/.style={thick, black, -Stealth},
        arc_red/.style={thick, red, -Stealth},
        arc_arrow/.style={thick, blue, -Stealth}
    ]

    % =========================================================
    % 1. TOP LEFT: Assembled Translation Surface
    % =========================================================
    \begin{scope}[shift={(0, 6.3)}, scale=0.9] % 0.8 times original 0.85
        % Coordinate definitions mapped to enforce specific edge lengths
        % e_7*, e_6*, e_8*, e_1* -> Length = 3
        % e_2*, e_3*, e_4*, e_5* -> Length = 1.5
        \coordinate (00) at (0,0); \coordinate (02) at (0,3);
        \coordinate (20) at (3,0); \coordinate (22) at (3,3); \coordinate (24) at (3,4.5);
        \coordinate (40) at (4.5,0); \coordinate (42) at (4.5,3); \coordinate (44) at (4.5,4.5);
        \coordinate (62) at (7.5,3); \coordinate (64) at (7.5,4.5);

        % Edges
        \draw[thick, black, midarrow] (00) -- (20) node[midway, below, text=red] {$e_7^*$};
        \draw[thick, black, midarrow] (02) -- (22) node[midway, above, text=red] {$e_7^*$};
        \draw[thick, black, midarrow] (00) -- (02) node[midway, left, text=red] {$e_6^*$};
        \draw[thick, black, midarrow] (20) -- (22) node[midway, right, text=red] {$e_8^*$};

        \draw[thick, red, midarrow] (20) -- (40) node[midway, below, text=red] {$e_5^*$};
        \draw[thick, black, midarrow] (40) -- (42) node[midway, right, text=red] {$e_6^*$};
        \draw[thick, green!70!black, midarrow] (22) -- (42) node[midway, below, text=red] {$e_4^*$};

        \draw[thick, blue, midarrow] (22) -- (24) node[midway, left, text=red] {$e_2^*$};
        \draw[thick, red, midarrow] (24) -- (44) node[midway, above, text=red] {$e_5^*$};
        \draw[thick, red, midarrow] (42) -- (44) node[midway, right, text=red] {$e_3^*$};

        \draw[thick, black, midarrow] (42) -- (62) node[midway, below, text=red] {$e_1^*$};
        \draw[thick, black, midarrow] (44) -- (64) node[midway, above, text=red] {$e_1^*$};
        \draw[thick, blue, midarrow] (62) -- (64) node[midway, right, text=red] {$e_2^*$};

        % --- Corner Arcs (Strictly Anti-Clockwise Rotations mapped to new coords) ---
        \def\r{0.3}
        
        % Black Arcs
        \draw[arc_black] (\r, 0) arc (0:90:\r);                 
        \draw[arc_black] (0, 3-\r) arc (270:360:\r);            
        \draw[arc_black] (4.5, \r) arc (90:180:\r);               
        \draw[arc_black] (4.5-\r, 3) arc (180:270:\r);            
        \draw[arc_black] (4.5, 3+\r) arc (90:180:\r);             
        \draw[arc_black] (4.5+\r, 3) arc (0:90:\r);               
        \draw[arc_black] (4.5-\r, 4.5) arc (180:270:\r);            
        \draw[arc_black] (4.5, 4.5-\r) arc (270:360:\r);            

        % Red Arcs
        \draw[arc_red] (3, \r) arc (90:180:\r);                 
        \draw[arc_red] (3+\r, 0) arc (0:90:\r);                 
        \draw[arc_red] (3-\r, 3) arc (180:270:\r);              
        \draw[arc_red] (3, 3-\r) arc (270:360:\r);              
        \draw[arc_red] (3+\r, 3) arc (0:90:\r);                 
        \draw[arc_red] (3, 4.5-\r) arc (270:360:\r);              
        \draw[arc_red] (7.5, 3+\r) arc (90:180:\r);               
        \draw[arc_red] (7.5-\r, 4.5) arc (180:270:\r);              

        % Vertices
        \node[vertex_black] at (00) {}; \node[vertex_black] at (02) {};
        \node[vertex_red] at (20) {};   \node[vertex_red] at (22) {}; \node[vertex_red] at (24) {};
        \node[vertex_black] at (40) {}; \node[vertex_black] at (42) {}; \node[vertex_black] at (44) {};
        \node[vertex_red] at (62) {};   \node[vertex_red] at (64) {};
    \end{scope}

    % =========================================================
    % 2. TOP RIGHT: Vertex Link Circles
    % =========================================================
    % Top-row separation comparable to Figure 2 after shrinking the left surface
    \begin{scope}[shift={(9.0, 8.3)}, scale=0.7]
    
        % Left Circle (Black Vertex)
        \begin{scope}[shift={(0,0)}]
            \draw[thick, black] (0,0) circle (2.5);
            \draw[thick, green!70!black, -Stealth] (0,0) -- (180:2.5) node[pos=0.7, below] {$e_4^*$};
\draw[thick, red, midarrow] (0:2.5) -- (0,0) node[pos=0.3, below] {$e_5^*$};
\draw[thick, red, -Stealth] (0,0) -- (135:2.5) node[pos=0.7, above right=-2pt] {$e_3^*$};
\draw[thick, red] (45:2.5) -- (0,0) node[pos=0.3, above left=-2pt] {$e_3^*$};

            \def\r{0.9}
            \draw[arc_arrow] (45:\r) arc (45:135:\r) node[midway,above=5pt] {$\pi$};
            \draw[arc_arrow] (135:\r) arc (135:180:\r) node[midway, left=5pt] {$\pi/2$};
            \draw[arc_arrow] (180:\r) arc (180:360:\r) node[midway, below=1pt] {$2\pi$};
            \draw[arc_arrow] (0:\r) arc (0:45:\r) node[midway, right=5pt] {$\pi/2$};
            \fill[black] (0,0) circle (2.5pt);
        \end{scope}

        % Right Circle (Red Vertex)
        \begin{scope}[shift={(5.3,0)}]
            \draw[thick, black] (0,0) circle (2.5);
            \draw[thick, red, -Stealth] (0,0) -- (180:2.5) node[pos=0.7, below] {$e_5^*$};
\draw[thick, green!70!black, -Stealth] (0,0) -- (0:2.5) node[pos=0.7, below] {$e_4^*$};
\draw[thick, blue] (135:2.5) -- (0,0) node[pos=0.3, above right=-2pt] {$e_2^*$};
\draw[thick, blue, -Stealth] (0,0) -- (45:2.5) node[pos=0.7, above left=-2pt] {$e_2^*$};

            \def\r{0.9}
            \draw[arc_arrow] (45:\r) arc (45:135:\r) node[midway, above=1pt] {$\pi$};
            \draw[arc_arrow] (135:\r) arc (135:180:\r) node[midway, left=5pt] {$\pi/2$};
            \draw[arc_arrow] (180:\r) arc (180:360:\r) node[midway, below=1pt] {$2\pi$};
            \draw[arc_arrow] (0:\r) arc (0:45:\r) node[midway, right=5pt] {$\pi/2$};
            \fill[red] (0,0) circle (2.5pt);
        \end{scope}
    \end{scope}

    % =========================================================
    % 3. MIDDLE: The graph G_DR
    % =========================================================
    \begin{scope}[shift={(2.5, 4.5)}, scale=0.85]
        \node at (-1.5, 0) {The graph $G_{DR}$:};
        \coordinate (V1) at (3, 0); \coordinate (V2) at (7, 0);
        
        \draw[thick, red] (V1) .. controls (1, 1) and (1, -1) .. (V1) node[midway, left=2pt] {$e_3^*$};
        \draw[thick, blue] (V2) .. controls (9, 1) and (9, -1) .. (V2) node[midway, right=2pt] {$e_2^*$};
        \draw[thick, red] (V1) to[bend left=40] node[above=2pt] {$e_5^*$} (V2);
        \draw[thick, green!70!black] (V1) to[bend right=40] node[below=2pt] {$e_4^*$} (V2);

        \node[vertex_black] at (V1) {};
        \node[vertex_red] at (V2) {};
    \end{scope}

    % =========================================================
    % TEXT SEPARATOR
    % =========================================================
    % Positioned between the G_{DR} graph and the bottom components
    \node[] at (5.5, 2.5) {Components after cutting the surface along $G_{DR}$};

    % =========================================================
    % 4. BOTTOM: Components S1, S2, S3 (Preserved Dimensions)
    % =========================================================
    \begin{scope}[shift={(0.8, 0)}, scale=0.64]
        
        \path (-0.5, -3.6) rectangle (19.9, 3.2);

        % --- S1 Component (a disk: the square bounded by e_2^*, e_5^*, e_3^*, e_4^*) ---
        \begin{scope}[shift={(0, 0)}]
            \node at (2, 2.8) {$S_1$};
            \draw[thick, blue] (0.5, -1.5) -- (0.5, 1.5);
            \node[blue, left] at (0.5, 0) {$e_2^*$};
            \draw[thick, red] (0.5, 1.5) -- (3.5, 1.5);
            \node[red, above] at (2, 1.5) {$e_5^*$};
            \draw[thick, red] (3.5, -1.5) -- (3.5, 1.5);
            \node[red, right] at (3.5, 0) {$e_3^*$};
            \draw[thick, green!80!black] (0.5, -1.5) -- (3.5, -1.5);
            \node[green!80!black, below] at (2, -1.5) {$e_4^*$};

            \filldraw[fill=red, draw=red, thick] (0.5, -1.5) circle (2.5pt);
            \filldraw[fill=red, draw=red, thick] (0.5, 1.5) circle (2.5pt);
            \filldraw[black] (3.5, 1.5) circle (2.5pt);
            \filldraw[black] (3.5, -1.5) circle (2.5pt);
        \end{scope}

        % --- S2 Component ---
        \begin{scope}[shift={(7.5, 0)}]
            \node at (2, 2.8) {$S_2$};
            \draw[thick, red] (0, 0) ellipse (0.3 and 1);
            \node[red, left=1pt, inner sep=1pt] at (-0.3, 0) {$e_3^*$};
            \draw[thick, blue] (4, 0) ellipse (0.3 and 1);
            \node[blue, right=1pt, inner sep=1pt] at (4.3, 0) {$e_2^*$};
            
            \draw[thick, black] (0, 1) -- (4, 1);
            \draw[thick, black] (0, -1) -- (4, -1);

            \filldraw[black] (0, 1) circle (2.5pt);
            \filldraw[fill=red, draw=red, thick] (4, 1) circle (2.5pt);
        \end{scope}

        % --- S3 Component ---
        % Horizontal scaling: 0.9; vertical scaling: 0.7.
        % Scale the drawing only, keeping all math labels in the
        % parent coordinate system so their typography is unchanged.
        \begin{scope}[shift={(16.9, 0)}, xscale=0.9, yscale=0.7]
            \coordinate (VB) at (-1.8, 1.2); \coordinate (VR) at (1.8, 1.2);
            \draw[thick] (VB) .. controls (-3, -5.5) and (3, -5.5) .. (VR);
            \draw[thick, red] (VB) to[bend left=25] (VR);
            \draw[thick, green!80!black] (VB) to[bend right=25] (VR);
            \draw[thick, black] (0,-0.3) to[bend left=20] (0,-2);
            \draw[thick, black] (0,-0.3) to[bend right=20] (0,-2);
            \filldraw[red] (VB) circle (2.5pt);
            \filldraw[black] (VR) circle (2.5pt);
        \end{scope}
        \node at (16.9, 2.8) {$S_3$};
        \node[red] at (16.9, 1.54) {$e_5^*$};
        \node[green!80!black] at (16.9, 0.28) {$e_4^*$};
    \end{scope}

    \end{tikzpicture}
    \caption{Top left: Translation surface in $\mathcal{H}(1,1)$ with its short edge subgraph $G_{DR}$ with edges $e^*_2, e^*_3,e^*_4$ and $e^*_5$. Top right: two disks centered at the two cone points, each having cone angle \(4\pi\). Bottom: Cutting the surface along $G_{DR}$ we obtain the complementary components $S_1$, $S_2$ and $S_3$. Here $S_1$ is a disk, $S_2$ is an annulus and $S_3$ has genus $1$ and one boundary component.}
    \label{fig:G_DR two cone points}
\end{figure}
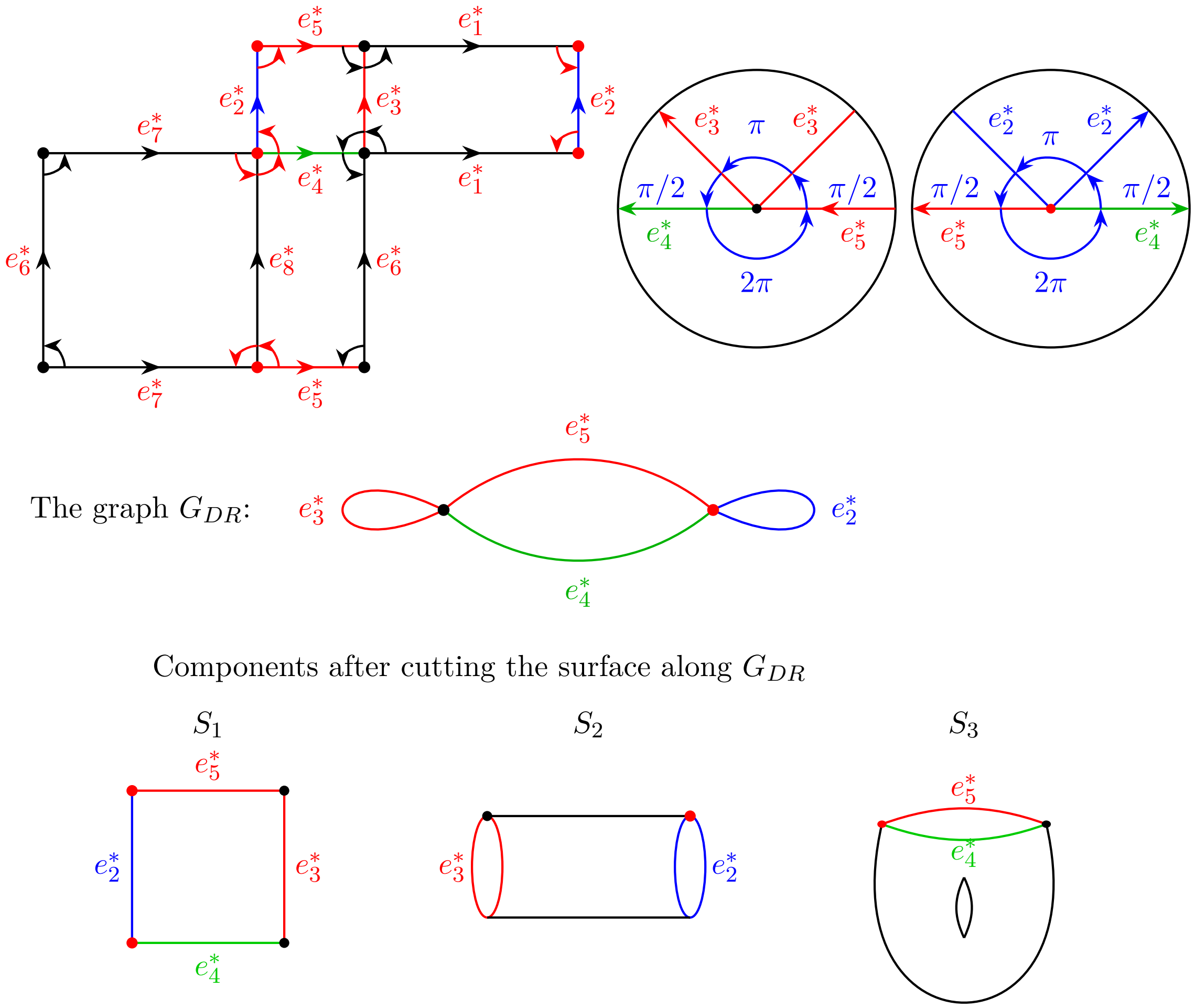

We now cut $S$ open along the embedded graph $G_{DR}$. Let $M$ be the metric completion of one of the connected components of $S \setminus G_{DR}$. We call such a component a \textit{complementary component}.  Each component $M$ is a surface whose boundary $\partial M$ is piecewise geodesic and contains copies of the saddle connections in $G_{DR}$. Figures~\ref{fig:short-edge-cut} and~\ref{fig:G_DR two cone points} illustrate the cutting construction using examples of surfaces with one and two cone points, respectively. The angles $(\beta_{i,j})_{i,j}$ are in one-to-one correspondence with the boundary-corner angles of the surfaces in the decomposition. Let $M_j$ be one such component, with interior corner angles $(\beta^j_k)_{k =1,\ldots,m_j}$. We distinguish two cases.\\
\\

\textit{Case 1: All cone points are active}\\ 
\\
In this case there are no cone points in the interior of a component $M_j$, and the boundary arcs are geodesic. The Gauss-Bonnet theorem \eqref{eq:Gauss-Bonnet} applied to $M_j$ gives
\begin{equation}\label{eq:GB}
   \sum_{k=1}^{m_j}(\pi-\beta^j_k)=2\pi\chi(M_j),
   \qquad\text{equivalently}\qquad
   \sum_{k=1}^{m_j}(\beta^j_k-\pi)=-2\pi\chi(M_j).
\end{equation}
\Needspace{7\baselineskip}
If a complementary component is a topological disk $D$, then $\chi(D)=1$, which has the wrong sign for the lower bound below, so we discard this contribution. Every non-disk component $M_j$ has $\chi(M_j)\le0$. For instance, Figure~\ref{fig:short-edge-cut} depicts the graph $G_{DR}$ for an L-shaped translation surface with a single cone point, along with the complementary components resulting from cutting the surface along $G_{DR}$. Let $M_1,\ldots,M_q$ be the complementary components that are not disks. Discarding disk components and using $x_+\ge x$ in \eqref{eq:unified-sector} yields
\begin{equation}\label{eq:all-active-area}
 \Area(S)\ge
 \frac\pi4(2g+n-2)\ell_1^2
 +\pi\Delta_R\sum_{j=1}^q(-\chi(M_j)).
\end{equation}

\textit{Case 2: One cone point is active and one cone point is inactive}\\ 
\\
It remains to consider the case of a surface with two cone points in which exactly one cone point is active. Say $p_1$ is active while $p_2$ is inactive. Then every short edge is a self-edge at $p_1$, and $p_2$ lies in a unique complementary component $M_h$. If $M_h$ is not a disk, then the Gauss-Bonnet formula \eqref{eq:Gauss-Bonnet} gives
\begin{equation}\label{eq:GB-singular}
 \sum_{k=1}^{m_h}(\beta^h_k-\pi)
 =-2\pi\chi(M_h)-2\pi k_2.
\end{equation}
The inactive disk term in \eqref{eq:unified-sector} contributes $\pi\Delta_R(k_2+1)$. If $M_h$ is not a disk, then using $x_+\ge x$ together with \eqref{eq:GB-singular}, the contribution from $M_h$ and the inactive disk term is at least
\[
 \pi\Delta_R(k_2+1)
 +\frac{\Delta_R}{2}\bigl(-2\pi\chi(M_h)-2\pi k_2\bigr)
 =\pi\Delta_R\bigl(1-\chi(M_h)\bigr).
\]
Thus the curvature term $k_2$ cancels and leaves one extra unit. If $M_h$ is a disk, discarding its angular contribution and using $k_2+1\ge 1$ gives the same conclusion. Therefore in this case we have
\begin{equation}\label{eq:one-active-area}
 \Area(S)\ge
 \frac{\pi g}{2}\ell_1^2
 +\pi\Delta_R\left(1+\sum_{j=1}^q(-\chi(M_j))\right).
\end{equation}
This is slightly stronger than \textit{Case 1}.\\
\\
We conclude in total:

\begin{lemma}[Euler-corrected area estimate]\label{lem:euler-area} Let $S$ be a translation surface with $n =1$ or $n=2$ cone points. Assume that $G_{DR}$ is nonempty, and let $M_1,\ldots,M_q$ be its non-disk complementary components. Then
\begin{equation}\label{eq:euler-area}
\Area(S)\ge
 \frac\pi4(2g+n-2)\ell_1^2
 +\pi\Delta_R\sum_{j=1}^q(-\chi(M_j)).
\end{equation}
\end{lemma}

To keep track of the topology of the decomposition, we glue all disk components in the decomposition to the graph $G_{DR}$. More precisely, consider the filled two-dimensional complex:
\[
   C_R:=G_{DR}\cup\bigcup_{D\text{ a disk comp.}}D.
\]

\begin{lemma}[Disk filling and ambient homology]\label{lem:disk-fill}
The images of $H_1(G_{DR},\Z)$ and $H_1(C_R,\Z)$ in $H_1(S,\Z)$ coincide.
\end{lemma}

\begin{proof}
Attach the disk components one at a time.  Attaching a disk can only kill the homology class of its boundary. But in $S$ this boundary already bounds the disk. Hence the image in $H_1(S,\Z)$ does not change.
\end{proof}

\section{Homology rank of the short edge subgraph}\label{sec:rank}

Let $N_R:=N(C_R)$ be a sufficiently small regular neighborhood of $C_R$. By Lemma~\ref{lem:disk-fill},
\[
 r_R =  \rank\im\bigl(H_1(N_R,\Z)\to H_1(S,\Z)\bigr).
\]
By Proposition \ref{prop:subsurface}, this homology image is primitive. Write $N_1,\ldots,N_p$, where $p\in\{1,2\}$, for the connected components of $N_R$ and let $M_1,\ldots,M_q$ be the complementary non-disk components. These complementary components may be chosen as small inward deformations of the non-disk components obtained by cutting along $G_{DR}$; hence they are homeomorphic to the components used in Lemma~\ref{lem:euler-area}, and in particular their Euler characteristics agree. Let $b_j$ be the number of boundary components of $M_j$ and set
\[
 g_N:=\sum_{i=1}^p g(N_i),\qquad
 g_M:=\sum_{j=1}^q g(M_j) \quad \text{ \ and \ }
 l:=\sum_{j=1}^q b_j.
\]
The boundary components are simple closed curves in $\partial N_R$; they are not individual saddle connections in $G_{DR}$. Let $G_{NM}$ be the bipartite incidence graph that has a vertex for each $N_i$, one vertex for each $M_j$, and whose $l$ edges correspond to the common boundary curves. Since $S$ is connected, $G_{NM}$ is connected. Its first Betti number $b_1(G_{NM})$ is therefore
\begin{equation}\label{eq:incidence-betti}
 b_1(G_{NM}): =b=l-p-q+1.
\end{equation}
The rank computation in \cite{bdmm}, Proposition 3.1 gives
\begin{equation}\label{eq:rank-formulas}
 r_R=2g_N+b,
 \qquad
 g=g_N+g_M+b.
\end{equation}

\begin{lemma}[Topological estimate]\label{lem:topological}
With this notation,
\begin{equation}\label{eq:topological}
 \sum_{j=1}^q(-\chi(M_j))\ge g-r_R.
\end{equation}
\end{lemma}

\begin{proof}
Equations \eqref{eq:incidence-betti} and \eqref{eq:rank-formulas} give with the Euler characteristic for surfaces with boundary
\begin{equation}\label{eq:euler-exact}
 \sum_{j=1}^q(-\chi(M_j))
 =2g_M+l-2q
 =2g-r_R+p-q-1.
\end{equation}
To obtain a bound depending only on $r_R$, separate the $M_j$ into $q_0$ components with $g_j=0$ and $q_+$ components with $g_j>0$. If $g_j=0$, then, since $M_j$ is not a disk, it has at least two boundary components; hence $b_j\ge2$ and $M_j$ contributes at least one to $\sum_{j=1}^q(b_j-1)=l-q=b+p-1$. If $g_j>0$, then $M_j$ contributes at least one to $g_M$. So
\[
 q_0\le\sum_{j=1}^q(b_j-1)=l-q=b+p-1,
 \qquad q_+\le g_M.
\]
Consequently $q\le b+p-1+g_M\le g+p-1$. Substitution in \eqref{eq:euler-exact} proves the claim.
\end{proof}

Combining the area estimates of Section~\ref{sec:sectors} with Lemma~\ref{lem:topological} gives a single statement covering both strata.

\begin{proposition}[Rank-sensitive area inequalities]\label{prop:rank-area} Let $S$ be a translation surface with $n=1$ or $n=2$ cone points. Suppose that $G_{DR}$ is nonempty and $r_R < g$. Then

\begin{align}
 R^2&\le\frac{\ell_1^2}{4}
 +\frac{4g-(2g-1)\ell_1^2/4}{g-r_R}, && n=1,\label{eq:Rbound-one}\\
 R^2&\le\frac{\ell_1^2}{4}
 +\frac{4g-g\ell_1^2/2}{g-r_R}, && n=2.\label{eq:Rbound-two}
\end{align}
\end{proposition}

\begin{proof}
By Lemma \ref{lem:euler-area} and Lemma \ref{lem:topological},
\[
4\pi g=\Area(S)
\ge
\frac{\pi}{4}(2g+n-2)\ell_1^2
+
\pi\left(R^2-\frac{\ell_1^2}{4}\right)(g-r_R).
\]
Since $r_R<g$, solving for $R^2$ gives
\[
R^2
\le
\frac{\ell_1^2}{4}
+
\frac{4g-\frac{1}{4}(2g+n-2)\ell_1^2}{g-r_R}.
\]
For $n=1$ this is \eqref{eq:Rbound-one}, while for $n=2$ it is \eqref{eq:Rbound-two}.
\end{proof}

\section{Length estimates for a partial homology basis}\label{sec:successive}

For $L>0$, let $D_L\subset G_D$ be the union of all dual edges of length at most $L$, and define
\begin{equation}\label{eq:sigma}
 \sigma_k^D:=\min\left\{L>0:
 \rank\im\bigl(H_1(D_L,\Z)\to H_1(S,\Z)\bigr)\ge k\right\}.
\end{equation}

The minimum exists because $G_D$ has finitely many edges and the full graph $G_D$ maps onto $H_1(S,\Z)$.

\begin{proposition}[Successive dual-edge minima]\label{prop:sigma}
Let $S$ be a translation surface with $n=1$ or $n=2$ cone points. Then 
\begin{equation}\label{eq:sigma-unified}
 (\sigma_k^D)^2\le
 \frac{16g-(g+k+n-3)\ell_1^2}{g-k+1}  \quad \text{ \ for all \ } k \in \{1,2,\ldots,g\}
\end{equation}
Furthermore
\begin{equation}\label{eq:sigma-coarse}
 \sigma_k^D\le4\sqrt{\frac{g}{g-k+1}}  \quad \text{ \ for all \ } k \in \{1,2,\ldots,g\}.
\end{equation}
\end{proposition}

\begin{proof}
Set $R=\sigma_k^D/2$. Then $G_{DR}$ consists of the edges of length strictly smaller than $\sigma_k^D$, so $r_R\le k-1$. If $G_{DR}$ is nonempty, Proposition~\ref{prop:rank-area} and the fact that the numerator $4g-(2g+n-2)\ell_1^2/4$ is nonnegative by \eqref{eq:ell1-bound-general} give
\[
 \frac{(\sigma_k^D)^2}{4}
 \le\frac{\ell_1^2}{4}
 +\frac{4g-(2g+n-2)\ell_1^2/4}{g-k+1},
\]
which is \eqref{eq:sigma-unified}. If $G_{DR}$ is empty, Lemma~\ref{lem:shortest-dual} shows that $G_D$ has an edge of length $\ell_1$. Emptiness gives $\sigma_k^D\le\ell_1$, while every dual edge is a saddle connection and hence $\sigma_k^D\ge\ell_1$. Thus $\sigma_k^D=\ell_1$, and \eqref{eq:ell1-bound-general} implies \eqref{eq:sigma-unified}. Dropping the nonpositive correction in its numerator proves \eqref{eq:sigma-coarse}.
\end{proof}

In the case of two cone points, if the unique shortest dual edge joins $p_1$ to $p_2$, then the subgraph consisting of edges of length at most $\ell_1$ is a single edge and has trivial first homology. Consequently $\sigma_k^D>\ell_1$ for every $k\ge 1 $, and this joining edge belongs to the strict subgraph $G_{DR}$ used above. Thus this configuration is covered by the nonempty case. It remains to turn the rank thresholds into actual cycles. Here we distinguish the two cases. 

\subsection*{Estimates in the stratum $\mathcal{H}(2g-2)$}

Every edge of $G_D$ is already a saddle loop. We now select actual edges. To this end we order the edges of $G_D$ by non-decreasing length. We now proceed stepwise, retaining an edge whenever its homology class increases the rank of the subgroup generated by the previously retained classes and removing it otherwise. Let $e^*_i$ be the $i$th retained edge and set $\alpha_i=e^*_i$. By construction,
\begin{equation}\label{eq:greedy-one}
 \ell(\alpha_i)=\sigma_i^D.
\end{equation}
Indeed, below the length level $\sigma_i^D$ the homology rank is less than $i$, whereas at $\sigma_i^D$ it is at least $i$; scanning all edges of the same length before moving to a larger length handles ties. For $1\le k\le g$, let
\[
   G_{rk}:=\alpha_1\cup\cdots\cup\alpha_k.
\]
By construction, the image of $H_1(G_{rk},\Z)$ in $H_1(S,\Z)$ has rank $k$. Since $G_{rk}$ is an embedded graph, a sufficiently small regular neighborhood of $G_{rk}$ deformation retracts onto $G_{rk}$. Hence Proposition \ref{prop:subsurface} implies that $\langle ([\alpha_i])_{i=1,\ldots,k} \rangle \subset H_1(S,\Z)$ is primitive, and therefore can be extended to a homology basis. Combining \eqref{eq:greedy-one} with Proposition~\ref{prop:sigma} yields the following theorem.

\begin{theorem}[Half-rank bound in $\cH(2g-2)$]\label{thm:main}
Let $S\in\cH(2g-2)$ be a translation surface of genus $g\ge2$ with $\Area(S)=4\pi g$ and cone point $p$.  Let $\delta$ be a shortest saddle connection of length $\ell_1=\ell(\delta)$. Then there exist homologically independent saddle loops $(\alpha_i)_{i=1,\ldots,g}$ in the graph $G_D$ that can be extended to a basis of $H_1(S,\Z)$, such that
\begin{equation*}
   \ell(\alpha_i)\le 
    \sqrt{\frac{16g-(g+i-2)\ell_1^2}{g-i+1}} \le 4\sqrt{\frac{g}{g-i+1}} \quad \quad \text{ \ for all \ } i \in \{1,2,\ldots,g \}.
\end{equation*}
\end{theorem}

Then Corollary \ref{cor:fixed-proportion_intro} in the introduction follows directly. We also have:

\begin{corollary}[Linear total length]\label{cor:total}
The primitive rank-$g$ family from Theorem~\ref{thm:main} satisfies
\[
   \sum_{i=1}^g\ell(\alpha_i)<8g.
\]
\end{corollary}

\begin{proof}
Re-index with $j=g-i+1$.  Then
\[
   \sum_{i=1}^g\ell(\alpha_i)
   \le 4\sqrt g\sum_{j=1}^g\frac1{\sqrt j}
   <4\sqrt g\,(2\sqrt g)=8g.
\]
\end{proof}

Together with Theorem \ref{thm:main}, this proves Theorem \ref{thm:main_intro} from the introduction.

\subsection*{Estimates in the stratum $\mathcal{H}(k_1,k_2)$}

Choose a shortest edge $\tau$ joining $p_1$ to $p_2$ and use it as a spanning tree of $G_D$. For every other edge $e^*$, define its fundamental cycle by
\begin{equation}\label{eq:fundamental-cycle}
 a_{e^*}:=
 \begin{cases}
 e^*,&\text{if $e^*$ is a loop},\\
 e^*\cup \tau,&\text{if $e^*$ joins $p_1$ to $p_2$}.
 \end{cases}
\end{equation}

Moreover, for every $L>0$, the fundamental cycles associated with the non-tree edges of $D_L$ generate $H_1(D_L,\Z)$. If $D_L$ contains an edge joining $p_1$ to $p_2$, then $\tau\in D_L$, since $\tau$ is a shortest such edge. If $D_L$ contains no edge joining $p_1$ to $p_2$, then $D_L$ is the disjoint union of loops based at $p_1$ and $p_2$, and its first homology is generated by these loops.
Since $\tau$ is a shortest joining edge, $\ell(a_{e^*})\le2\ell(e^*)$ for any other edge $e^*$ joining $p_1$ with $p_2$. Order the non-tree edges by nondecreasing length and retain $e^*$ whenever $[a_{e^*}]$ increases the ambient rank. If $e^*_i$ is the $i$th retained edge and $\alpha_i=a_{e^*_i}$, then
\begin{equation}\label{eq:greedy-two}
 \ell(e^*_i)=\sigma_i^D,
 \qquad
 \ell(\alpha_i)\le2\sigma_i^D.
\end{equation}

The graph formed by $\tau,e^*_1,\ldots,e^*_k$ has first Betti number and ambient homology rank both equal to $k$. Using a small regular neighborhood of the graph, Proposition~\ref{prop:subsurface} shows that its ambient image is primitive. Together with Proposition~\ref{prop:sigma}, this proves Theorem~\ref{thm:two-main-intro} from the introduction in the following form.

\begin{theorem}[Half-rank bound in $\cH(k_1,k_2)$]\label{thm:two-main}
Let $S\in\cH(k_1,k_2)$, where $k_1+k_2=2g-2$, and let $\Area(S)=4\pi g$. There are homologically independent graph cycles $\alpha_1,\ldots,\alpha_g$ in $G_D$ whose classes form a primitive subgroup and satisfy
\[
 \ell(\alpha_i)\le
 2\sqrt{\frac{16g-(g+i-1)\ell_1^2}{g-i+1}}
 \le8\sqrt{\frac{g}{g-i+1}}, \quad
 \text{ \ for all \ } i \in \{1,2,\ldots,g \}.
\]
Moreover, $\sum_{i=1}^g\ell(\alpha_i)<16g$. 
\end{theorem}

\begin{proof}
The length estimates and primitivity were proven above. Arguing as in the proof of Corollary \ref{cor:total} gives the inequality for the sum. 
\end{proof}

As in the case of one cone point we have:

\begin{corollary}[Fixed positive proportion]\label{cor:two-fixed}
Let $S\in\cH(k_1,k_2)$, where $k_1+k_2=2g-2$, and let $\Area(S)=4\pi g$. For every $0<\lambda<1$, there are $\lfloor\lambda g\rfloor$ homologically independent graph cycles that extend to an integral homology basis and satisfy
\[
 \ell(\alpha_i)\le\frac8{\sqrt{1-\lambda}},
 \quad
 \text{ \ for all \ } i \in \{1,2,\ldots,\lfloor\lambda g\rfloor \}.
\]
\end{corollary}

\section*{Acknowledgments and disclosure}

This manuscript was developed from preliminary notes and subsequent mathematical discussion between the authors and OpenAI's ChatGPT. The system assisted with synthesis, organization, and editorial drafting. The authors take complete responsibility for the mathematical claims, the references, and any version submitted for circulation or publication.

\vspace{0.4cm}
\noindent Peter Buser \\
\noindent Department of Mathematics, Ecole Polytechnique F\'ed\'erale de Lausanne\\
\noindent Station 8, 1015 Lausanne, Switzerland\\
\noindent e-mail: \textit{peter.buser@epfl.ch}\\
\\
\noindent Achintya Dey \\
\noindent Department of Mathematics, Indian Institute of Technology Kanpur\\
\noindent Kanpur 208016, Uttar Pradesh, India\\
\noindent e-mail: \textit{achintyadey77459@gmail.com}\\
\\
\noindent Eran Makover\\
\noindent Department of Mathematics, Central Connecticut State University\\
\noindent 1615 Stanley Street, New Britain, CT 06050, USA\\
\noindent e-mail: \textit{makovere@ccsu.edu}\\
\\
\noindent Bjoern Muetzel \\
\noindent Department of Mathematics, Eckerd College \\
\noindent 4200 54th Avenue South, St. Petersburg, FL 33711, USA\\
\noindent e-mail: \textit{bjorn.mutzel@gmail.com}

\end{document}